\documentclass{article}

\usepackage{authblk,amsmath, amssymb, amsthm, bbm}
\usepackage{graphicx,url,enumerate,xcolor,eucal}

\newtheorem{theorem}{Theorem}[section]
\newtheorem{lemma}[theorem]{Lemma}
\newtheorem{proposition}[theorem]{Proposition}
\newtheorem{corollary}[theorem]{Corollary}
\theoremstyle{definition}
\newtheorem{definition}[theorem]{Definition}
\newtheorem{example}[theorem]{Example}
\newtheorem{remark}[theorem]{Remark}

\newcommand{\I}{\mathbbm{i}\mspace{1mu}}
\newcommand{\zexp}{\mathfrak{exp}\mspace{1mu}}
\newcommand{\zlog}{\mathfrak{Log}\mspace{1mu}}
\newcommand{\Log}{{\rm Log}}
\newcommand{\zcosh}{\mathfrak{cosh}\mspace{1mu}}
\newcommand{\zsinh}{\mathfrak{sinh}\mspace{1mu}}
\newcommand{\zcos}{\mathfrak{cos}\mspace{1mu}}
\newcommand{\zsin}{\mathfrak{sin}\mspace{1mu}}
\newcommand{\zacosh}{\mathfrak{arccosh}\mspace{1mu}}
\newcommand{\zasinh}{\mathfrak{arcsinh}\mspace{1mu}}
\newcommand{\zacos}{\mathfrak{arccos}\mspace{1mu}}
\newcommand{\zasin}{\mathfrak{arcsin}\mspace{1mu}}

\newcommand{\zco}{\mathfrak{C}\mspace{1mu}}
\newcommand{\zdu}{\mathfrak{D}\mspace{1mu}}
\newcommand{\M}{\mathbb{M}}
\newcommand{\Ann}{\mathfrak{A}}

\newcommand{\CZ}{\mathbb{C}\mathfrak{Z}}

\DeclareMathOperator{\tr}{tr}

\newcommand{\zm}{\mathbf{0}}
\newcommand{\mI}{\mathbb{I}}

\numberwithin{equation}{section}

\title{Zeon Matrix Functions and the Zeon Matrix Principal Annihilator Polynomial}
\author{G.~Stacey Staples\footnote{Email: sstaple@siue.edu}}
\affil{Department of Mathematics \&
Statistics\\
Southern Illinois University Edwardsville\\
Edwardsville, IL 62026-1653\\
USA}

\date{}  

\begin{document}

\maketitle

\begin{abstract}
In this paper, representations of matrices with zeon entries are used to obtain the minimal polynomial of a zeon matrix.  A representation-independent ``principal annihilator polynomial'' is then defined and used to construct a formulation of Putzer's algorithm  for computing zeon matrix exponentials as finite sums of matrix products, and corresponding zeon matrix elementary functions.  Zeon matrix inverse functions are expressed in terms of zeon matrix logarithms and square roots.  Finally, graph-theoretic interpretations and applications of zeon matrix functions are discussed. 
\\
MSC Class: 15B33, 15A16, 81R05, 05C25
\end{abstract}

\section{Introduction}

We consider functions of matrices having entries in a finite-dimensional complex zeon algebra, which we denote by $\CZ_n$.  This algebra, which is generated by commuting null-squares, can be thought of as a commutative fermion algebra\footnote{The name ``zeon algebra'' is attributed to Feinsilver, who emphasized their relationship to both bosons and fermions~\cite{Feinsilverzeons}.}.  Combinatorial properties and applications of these algebras have been explored in numerous works in recent years, including papers by Neto~\cite{NetoSIAM} and Mansour and Schork~\cite{Mansour}.

Matrices with zeon entries have proven particularly well-suited for graph-theoretic applications.  As motivation, we consider a matrix exponential that is reduced to a finite sum by virtue of the zeon algebra.  When $\Phi$ is the nilpotent adjacency matrix of a graph $G=(V,E)$ on $n$ vertices, the exponential of $\Phi$ takes the form
\begin{equation*}
\zexp(\Phi)=\sum_{m=0}^{\kappa(\Phi)-1}\frac{1}{m!}\Phi^m=\mI+\Psi
\end{equation*}
where $\Psi$ is another nilpotent matrix and $\kappa(\Phi)$ is the least positive integer $\kappa$ for which $\Phi^\kappa=\zm$.  Off-diagonal entries of $\Psi$ enumerate vertex sets on which paths exist in $G$ and count the number of distinct paths existing on each set of vertices.
Moreover,  the diagonal entries of $\Psi$ enumerate vertex sets on which cycles exist and count the number of distinct cycles on each vertex set.

However, not all zeon matrices are nilpotent.  For example, the zeon combinatorial Laplacian of a graph having no isolated vertices is invertible.  It has been shown that the zeon Laplacian's matrix inverse counts the paths and cycles in a finite graph \cite{zeon laplacian}.  Further, the Laplacian's eigenvalues count cycles based at vertices of unique degree \cite{zeon laplacian eigenvalues}.  

We begin with essential definitions, terminology and properties of zeons in Section \ref{preliminaries}.  Zeon matrix representations are introduced in Section \ref{zeon representations}, where the minimal polynomial of a zeon element is introduced.  

Matrices over zeon algebras are considered in Section \ref{minpoly section}, where the minimal polynomial of a zeon matrix $\Psi$ is defined as the minimal polynomial of its complex representation $\varrho(\Psi)$. The minimal polynomial is then used to express the inverse of a nonsingular zeon matrix as a finite power series.  The representation-independent {\em principal annihilator polynomial} of $\Psi$ is defined as a convenient alternative to the minimal polynomial, and some bounds on polynomial degrees are established.  

Using the principal annihilator polynomial, Putzer's algorithm for computing matrix exponentials is extended to zeon matrices in Section \ref{Putzer section}, where other zeon matrix functions ($\zsinh$, $\zcosh$, $\zsin$, $\zcos$)  are defined in terms of the zeon matrix exponential $\zexp$. 

Zeon matrix logarithms appear in Section \ref{logarithm section}, where a result of Cardoso for computing matrix logarithms as finite sums is extended to zeon matrices. Matrix inverse functions ($\zasin$, $\zasinh$, $\zacos$, $\zacosh$) are also recovered in terms of logarithms and square roots.

Graph-theoretic interpretations and applications of matrix functions are explored in some detail in Section \ref{graph-theoretic} before concluding with a brief summary and discussion of directions for further research in Section \ref{conclusion}.  

\subsection{Preliminaries}\label{preliminaries}

For a detailed treatment of zeon algebras beyond the essentials presented here, the interested reader is directed to the book \cite{CAZ}.  

For $n\in\mathbb{N}$,  let $\CZ_n$ denote the complex Abelian algebra generated by the collection $\{\zeta_{\{i\}}: 1\le i\le n\}$ along with the scalar $1=\zeta_\varnothing$ subject to the following multiplication rules:
\begin{gather*}
\zeta_{\{i\}}\,\zeta_{\{j\}}=\zeta_{\{i,j\}}=\zeta_{\{j\}}\,\zeta_{\{i\}}\,\,\text{ \rm
for }i\ne j,\text{ \rm and}\\
{\zeta_{\{i\}}}^2=0\,\,\text{ \rm for }1\le i\le n.
\end{gather*}
It is evident that a general element $u\in\CZ_n$ can be expanded as $u=\displaystyle\sum_{I\in2^{[n]}}u_{I}\,\zeta_{I}$, or more simply as $\sum_I u_I\zeta_I$,  where $I\in2^{[n]}$ is a subset of the {\em $n$-set}, $[n]:=\{1,2,\ldots,n\}$, used as a multi-index, $u_{I}\in\mathbb{C}$, and $\displaystyle\zeta_{I}=\prod_{\iota\in I}\zeta_\iota$.  The algebra $\CZ_n$ is called the ($n$-particle) {\em complex zeon algebra}.  

As a complex vector space, this $2^n$-dimensional algebra has a canonical basis of  {\em basis blades} of the form $\{\zeta_I: I\subseteq [n]\}$.  The null-square property of the generators $\{\zeta_i:1\le i\le n\}$ guarantees that the product of two basis blades satisfies the following:\begin{equation}\label{blade product}
\zeta_I\zeta_J=\begin{cases}
\zeta_{I\cup J}& I\cap J=\varnothing,\\
0&\text{\rm otherwise.}
\end{cases}
\end{equation}
It should be clear that $\CZ_n$ is graded.  For non-negative integer $k$, the {\em grade-$k$ part} of element $u=\sum_I u_I\zeta_I$ is defined as \begin{equation*}
\langle u\rangle_k=\sum_{\{I:|I|=k\}}u_I\zeta_I.
\end{equation*}
An inner product is defined on $\CZ_n$ by sesquilinear linear extension of 
\begin{equation*}
\displaystyle\left<\sum_I u_I\zeta_I, v_J\zeta_J\right>=u_J\overline{v_J}.
\end{equation*}
The basis blades $\{\zeta_I: I\in 2^{[n]}\}$ form an orthonormal collection with respect to this inner product; thus, any element $u\in\CZ_n$ can be expanded as $\displaystyle u=\sum_{I}\left<u,\zeta_I\right>\zeta_I.$   Moreover, an inner product  norm is naturally induced on $\CZ_n$ by $\|u\|=\langle u,u\rangle^{1/2}$.    

The maximal ideal consisting of nilpotent zeon elements will be denoted by ${\CZ_n}^\circ=\{u\in \CZ_n: \zco u=0\}$. The multiplicative Abelian group of invertible zeon elements is denoted by \begin{equation*}
{\CZ_n}^\times=\CZ_n\setminus {\CZ_n}^\circ=\{u\in \CZ_n: \zco u\ne 0\}.
\end{equation*}

As a matter of convenience, we often separate the scalar part of a zeon element from the rest of it. To this end, for $z\in\CZ_n$ we write $\zco z=\langle z\rangle_0$ for the {\em scalar part} of $z$, and $\mathfrak{D}z=z-\zco z$ for the {\em dual part} of $z$.

Since $\CZ_n$ is an algebra, its elements form a multiplicative semigroup.  It is not difficult to see that $u\in\CZ_n$ is invertible if and only if $\zco u\ne 0$.  Moreover, the multiplicative inverse of $u$ is unique.  In particular, given $u\in\CZ$,  $u$ is uniquely invertible if and only if $\zco u\ne0$, and the inverse  is given by \begin{equation*}
u^{-1}=\frac{1}{\zco u}\sum_{j=0}^{\kappa-1}(-1)^{j}(\zco u)^{-j}(\mathfrak{D}u)^{j}.
\end{equation*}
Here, $\kappa$ denotes the least positive integer such that $(\mathfrak{D}u)^\kappa=0$.  The integer $\kappa=\kappa(\zdu u)$ is called the {\em index of nilpotency} of $\mathfrak{D}u$.

\subsection{Zeon Matrix Representations}\label{zeon representations}
\def\arraystretch{1.25}

It is essential to note that computations in $\CZ_n$ can be performed with complex square matrices of order $2^n$ as described below.  The representation of an $m\times m$ matrix with $\CZ_n$ entries will then be a square complex matrix of order $m2^n$.  

Begin by defining the matrix  $\eta=\begin{pmatrix}
0&0\\
1&0
\end{pmatrix}$
and observe that in terms of the Pauli matrices, $\eta=\frac{1}{2}(\sigma_x+\overline{\I}\sigma_y)$. Let $\eta^\dag$ denote the Hermitian conjugate of $\eta$.  In terms of Pauli matrices, $\eta$ satisfies the following identities:
\begin{align*}
\eta+\eta^\dag &=\sigma_x,\\
\eta-\eta^\dag &=\overline{\I}\sigma_y,\\
\eta\eta^\dag -\eta^\dag\eta&=\sigma_z,\\
\eta\eta^\dag+\eta^\dag\eta &=\sigma_0.
\end{align*}

In $\CZ_n$,  the matrix representation of $\zeta_{\{j\}}$ is defined by \begin{equation*}
\zeta_{\{j\}}\mapsto {\sigma_0}^{(n-j)}\otimes\eta\otimes{\sigma_0}^{\otimes(j-1)}
\end{equation*}
for each $j=1,\ldots, n$. The matrix representation of basis blade $\zeta_I$ is then given by \begin{align}\label{zeon rep}
\varrho(\zeta_I)&=\prod_{j\in I}\varrho(\zeta_{\{j\}})\nonumber\\
&=\prod_{j\in I}\left({\sigma_0}^{(n-j)}\otimes\eta\times{\sigma_0}^{\otimes(j-1)}\right).
\end{align}

\begin{definition}
Let $\varrho:\CZ_n\to\M_{2^n}(\mathbb{C})$ be defined by linear extension of \eqref{zeon rep}.  Given $u=\sum_I u_I\zeta_I\in\CZ_n$, the {\em matrix representation} of $u$ is given by  \begin{equation*}
\varrho(u)=\sum_I u_I\varrho(\zeta_I).
\end{equation*}
\end{definition}

\begin{example}
In $\CZ_1$, the element $a+b\,\zeta_{\{1\}}$ is represented by \begin{equation}\label{n=1 rep}
a\,\sigma_0+b\,\eta= a\begin{pmatrix}
1&0\\
0&1\end{pmatrix}+b\begin{pmatrix}0&0\\1&0\end{pmatrix}= \begin{pmatrix}
a&0\\
b&a\end{pmatrix},
\end{equation}
while in $\CZ_2$, the element $a+b\,\zeta_{\{1\}}+c\,\zeta_{\{2\}}+d\,\zeta_{\{1,2\}}$ is represented by \begin{equation*}
a \,{\sigma_0}^{\otimes 2}+b\,\eta\otimes{\sigma_0}+c\,\sigma_0\otimes\eta+d\,\eta^{\otimes 2}=\begin{pmatrix}
a&0&0&0\\
b&a&0&0\\
c&0&a&0\\
d&c&b&a\end{pmatrix}.
\end{equation*}
\end{example}

Each subset $I$ of the $n$-set $[n]=\{1,\ldots, n\}$ has unique binary representation of the form $b_1b_2\cdots b_n$, where \begin{equation*}
b_i=\begin{cases}
1&\text{\rm if }i\in I,\\
0&\text{\rm otherwise.}
\end{cases}
\end{equation*}
Hence, each zeon basis blade $\zeta_I$ has a unique binary string multi-index.  Each such binary string, in turn, has a unique representation as an integer $b(I)\in\{0, \ldots, 2^n-1\}$.

Recall that the Kronecker product of matrices is given by \begin{equation*}
A\otimes B=\begin{pmatrix}
a_{11}B&a_{12}B&\cdots&a_{1n}B\\
\vdots&&\ldots\\
a_{n1}B&a_{n2}B&\cdots &a_{nn}B
\end{pmatrix}.
\end{equation*}

\subsection{The structure of $\varrho(u)$}

Let $u=\sum_I u_I\zeta_I\in\CZ_n$, where the basis blades $\{\zeta_I: I\subseteq[n]\}$ of $\CZ_n$ are ordered by \begin{equation}\label{blade order}
\zeta_I\preceq\zeta_J\Leftrightarrow b_I\le b_J ,
\end{equation}
where $b_I=\sum_{\ell\in I} 2^\ell$ is the base-10 integer representation of the binary string representation of multi-index $I$.  For each integer $j=1, \ldots, 2^n$, let $e_j$ denote the standard unit coordinate vector, and observe that the natural vector space isomorphism $\CZ_n\to\mathbb{C}^{2^n}$ is given by the mapping $\zeta_I\mapsto e_{b_I+1}$.

\begin{proposition}\label{rep structure}
Let $u=\sum_I u_I\zeta_I\in\CZ_n$, and let $A=(a_{IJ})=\varrho(u)$ be the matrix representation of $u$ whose rows and columns are indexed by multi-indices in the ordering prescribed by \eqref{blade order}.  Then \begin{equation}\label{rep entries}
a_{IJ}=\begin{cases}
u_{I\setminus J}& \text{\rm if }J\subseteq I,\\
0& \text{\rm otherwise.}
\end{cases}
\end{equation}
\end{proposition}

\begin{proof}
Proof is by induction on $n$.  When $n=1$, the result follows from \eqref{n=1 rep} when one considers the ordered basis $\{\zeta_\varnothing, \zeta_{\{1\}}\}$.  Assume now that for any $u\in\CZ_n$, $\varrho(u)$ satisfies \eqref{rep entries}.  

Since $u\in\CZ_n$ implies $u\in\CZ_{n+1}$, the representation of $u\in\CZ_n$ as an element of $\CZ_{n+1}$ is given by 
\begin{equation*}
\varrho'(u)=\sigma_0\otimes\varrho(u)=\begin{pmatrix}
\varrho(u)&0\\
0&\varrho(u)
\end{pmatrix}.
\end{equation*}

On the other hand, any element of $u\in\CZ_n$ multiplied by $\zeta_{\{n+1\}}$ will have representation
 \begin{equation*}
\varrho'(u)=\eta\otimes\varrho(u)=\begin{pmatrix}
0&0\\
\varrho(u)&0\\
\end{pmatrix}.
\end{equation*}

Writing $u\in\CZ_{n+1}$ in the form $u=u'+u''$, where $u'\in\CZ_n$ and $u''=\zeta_{\{n+1\}}v$ for some $v\in\CZ_n$, we have \begin{equation*}
\varrho'(u)= \begin{pmatrix}
\varrho(u')&0\\
0&\varrho(u')
\end{pmatrix}+
\begin{pmatrix}
0&0\\
\varrho(v)&0\\
\end{pmatrix}\\
=\begin{pmatrix}
\varrho(u')&0\\
\varrho(v)&\varrho(u')
\end{pmatrix}.
\end{equation*}
\end{proof}

The matrix minimal polynomial of $\varrho(\psi)$ is independent of the algebra's dimension; that is, given $\psi\in\CZ_n$, the polynomial is the same for all representations $\varrho(\psi)\in\M_{2^{n'}}(\mathbb{C})$ for $n'\ge n$.  

\begin{lemma}\label{minpoly}
Let $\psi\in\CZ_n$.  Then the matrix minimal polynomial $g(t)$ of $\varrho(\psi)$ is \begin{equation*}
g(t)=\left(t-\zco \psi \right)^{\kappa(\zdu \psi))}.
\end{equation*}
\end{lemma}

\begin{proof}
Given $\psi\in\CZ_n$, we have $\zdu \psi=\psi-\zco\psi$.  It follows immediately that 
\begin{equation*}
(\psi-\zco\psi)^{\kappa(\zdu \psi)}=0.
\end{equation*}
Further, minimality of the index of nilpotency guarantees minimality of the polynomial degree.
\end{proof}

\section{Zeon Matrix Annihilator Polynomials}\label{minpoly section}

Given an $m\times m$ matrix $\Psi=(\psi_{ij})\in \M_m(\CZ_n)$, the complex matrix representation of $\Psi$ is the matrix $\varrho(\Psi)=(\varrho(\psi_{ij}))\in\M_{m2^n}(\mathbb{C})$.  In particular, $\varrho(\Psi)$ consists of $m^2$ blocks representing the elements of $\Psi$. 

\begin{definition}[Minimal Polynomial]
Let $\Psi\in\M_m(\CZ_n)$.  The {\em minimal polynomial} $g_\Psi(t)$ of $\Psi$ is defined to be the matrix minimal polynomial of the representation $\varrho(\Psi)$.  
\end{definition}

Observing that $\varrho(\Psi)\in\M_{m2^n}(\mathbb{C})$, computing the minimal polynomial of the representation can be tedious.  Motivated by Lemma \ref{minpoly}, a convenient alternative is to compute an annihilator polynomial using only the $m\times m$ scalar projection $\zco \Psi$, foregoing the construction of the matrix representation.

\begin{lemma}[Principal Annihilator Polynomial]\label{annpoly}
Let $\Psi\in\M_m(\CZ_n)$. An annihilator polynomial of $\Psi$ is given by
\begin{equation*}
\Ann_{\Psi}(t)=\left(g_\zco(t)\right)^{\kappa(g_\zco(\Psi))},
\end{equation*}
where $g_\zco(t)$ is the minimal polynomial of $\zco \Psi$.  
\end{lemma}

\begin{proof}
Letting $g_\zco(t)$ denote the minimal polynomial of $\zco \Psi$, it follows immediately that $\zco(g_\zco(\Psi))=\zm$, so that $g_\zco(\Psi)\in\M_m({\CZ_n}^\circ)$.  It now follows that 
\begin{equation*}
(g_\zco(\Psi))^{\kappa(g_\zco(\Psi))}=\zm.
\end{equation*}
\end{proof}

The polynomial $\Ann_\Psi(t)$ defined in Lemma \ref{annpoly} will be referred to as the {\em principal annihilator polynomial} of $\Psi$.  It provides a representation-free alternative to the minimal polynomial.  Moreover, it can be computed for matrices having entries in the zeon algebras of arbitrary dimension.

\begin{corollary}\label{minpoly degree bound}
Let $\Psi\in\M_m(\CZ_n)$, and let $\varrho(\Psi)$ be the scalar matrix representation of $\Psi$.  Then the minimal polynomial $g(t)$ of $\varrho(\Psi)$ satisfies $\deg(g(t))\le\deg(\Ann_\Psi(t))\le m(n+1)$.  
\end{corollary}

\begin{proof}
First, we note that for any scalar matrix $A\in\M_m(\mathbb{C})$ and nilpotent zeon matrix $\Xi\in\M_m({\CZ_n}^\circ)$, the product $A\Xi$ is in $\M_m({\CZ_n}^\circ)$ because ${\CZ_n}^\circ$ is an ideal.  It is not difficult to see that $\kappa(g_\zco(\Psi))\le n+1$, since the product $\zeta_I\zeta_J$ is either zero or is of grade $\sharp I+\sharp J$, which shows that the product of any $n+1$ matrices over ${\CZ_n}^\circ$ must be zero.  The result now follows from the fact that $\deg (g_\zco(t))\le m$ and $\kappa(g_\zco(\Psi))\le n+1$.
\end{proof}

\begin{remark}
For sheer convenience of computation, $g(t)=(g_\zco(t))^{n+1}$ is another annihilator polynomial any $\Psi\in\M_m(\CZ_n)$, as illustrated by Corollary \ref{minpoly degree bound}.  
\end{remark}

As an immediate corollary of Theorem \ref{annpoly}, we see that the distinct eigenvalues of the matrix representation of $\Psi\in\M_m(\CZ_n)$ are precisely the distinct eigenvalues of the scalar component $\zco\Psi=\Psi-\zdu\Psi$.

\begin{corollary}\label{rep eigenvalues}
Let $\Psi\in\M_m(\CZ_n)$.  Then $\lambda\in\mathbb{C}$ is an eigenvalue of $\varrho(\Psi)$ if and only if $\lambda$ is an eigenvalue of $\zco\Psi$.
\end{corollary}

A closed formula for the zeon matrix inverse is also obtained from the minimal polynomial (or any other annihilator polynomial), as seen in the next corollary.  

\begin{corollary}\label{zeon matrix inverse from minpoly}
Let $\Psi\in\M_m(\CZ_n)$ and let $g(t)=t^k+a_{k-1}t^{k-1}+\cdots+a_1t+a_0$ be the minimal polynomial of $\varrho(\Psi)$.  If $a_0\ne 0$, then the matrix inverse of $\Psi$ is given by \begin{equation*}
\Psi^{-1}=-\frac{1}{a_0}\left(\Psi^{k-1}+\sum_{j=1}^{k-1}a_j\Psi^{j-1}\right). 
\end{equation*}
\end{corollary}

\begin{proof}
The result follows immediately by observing that $g(\Psi)=\zm$ implies
\begin{align*}
-a_0\mI&=\Psi^k+a_{k-1}\Psi^{k-1}+a_{k-2}\Psi^{k-2}+\cdots+a_1\Psi+a_0\mI\\
&=\Psi\left(\Psi^{k-1}+a_{k-1}\Psi^{k-2}+a_{k-2}\Psi^{k-3}+\cdots+a_1\mI\right).
\end{align*}
\end{proof}

\begin{remark}
The condition $a_0\ne 0$ in Corollary \ref{zeon matrix inverse from minpoly} is both necessary and sufficient.  Moreover, it is equivalent to the condition $\det(\zco \Psi)\ne 0$.
\end{remark}

Let $\Psi\in\M_m(\CZ_n)$. Writing the minimal polynomial of $\zco\Psi$ in the form \begin{equation*}
 g_{\zco}(t)=(t-\lambda_1)^{m_1}\cdots(t-\lambda_k)^{m_k},
\end{equation*}
where $\lambda_1, \ldots, \lambda_k$ are the distinct eigenvalues of $\zco(\Psi)$ and $\sum_j m_j=\deg(g_\zco(t))\le m$.
It follows that the annihlator polynomial $\Ann_\Psi(t)$ of $\Psi$ can be written in the form \begin{equation}
\Ann_\Psi(t)=\prod_{j=1}^k (t-\lambda_j)^{\kappa\, m_j},
\end{equation}
where $\kappa=\kappa(g_\zco(\Psi))$ is the index of nilpotency of the matrix $g_\zco(\Psi)$.  Consequently, 
\begin{equation*}
\zm=\prod_{j=1}^k\left(\varrho(\Psi) -\lambda_j \mI_{m 2^n}\right)^{\kappa\,m_j}, 
\end{equation*}
so that $\zm=\prod_{j=1}^k\left(\Psi - \lambda_j \mI_{m}\right)^{\kappa\,m_j}$.  Expanding the annihilator polynomial,  we obtain \begin{equation*}
\Psi^{d\kappa}=u_1\Psi^{d\kappa-1}+\cdots+u_1\Psi+u_0\mI,
\end{equation*}
where $d=\deg(g_\zco(t))$ and $u_j\in\mathbb{C}$ for $j=0, \ldots, d\kappa-1$.  It follows that any convergent power series of $\Psi$ can be expressed as a finite linear combination of powers of $\Psi$.

\section{Putzer's Algorithm for Zeon Matrices}\label{Putzer section}

Putzer's algorithm provides a finite sum expression for the matrix exponential.  The number of terms in the expansion corresponds to the degree of the minimal polynomial of the associated matrix, as opposed to an infinite series expansion~\cite{Putzer}.   In this section, we extend Putzer's algorithm to matrices over the zeon algebra $\CZ_n$.   First, let us recall Putzer's algorithm in its original form.

\begin{description}
\item[Putzer's algorithm] 
Let $A$ be a square matrix of order $n$, and let $\lambda_1,  \ldots, \lambda_n$ be the (not necessarily distinct) eigenvalues of $A$ in some arbitrary but specified order.  Then
\begin{equation}
e^{At}=\sum_{j=0}^{n-1}r_{j+1}(t)P_j,
\end{equation}
where $P_0=\mI$ and $P_j$ is defined for $j=2, \ldots, n$ by \begin{equation}
P_j=\prod_{k=1}^j (A-\lambda_k\mI).
\end{equation}
Here, $r_1(t), \ldots, r_n(t)$ is the solution of the triangular system 
\begin{align*}
\dot{r}_1&=\lambda_1r_1 &\\
\dot{r}_j&=r_{j-1}+\lambda_j r_j &(j=2, \ldots, n)
\end{align*}
with initial values $r_1(0)=1$ and $r_j(0)=0$ for $j=2, \ldots, n$.
\end{description}

Putzer's algorithm works for any matrix annihilator polynomial.  We now use the principal annihilator polynomial to reformulate it for zeon matrices. 

\begin{theorem}[Putzer's algorithm for Zeon Matrices]\label{zeon Putzer}
Given $\Psi\in\M_m( \CZ_n)$, let $g_\zco(t)$ denote the minimal polynomial of $\zco\Psi$, and let $\{\lambda_1, \ldots, \lambda_\mu\}$ be the ordered zeros of the principal annihilator polynomial $\Ann_\Psi(t)=(g_\zco(t))^{\kappa(g_\zco(\Psi))}$.  The zeon matrix exponential $\zexp(\Psi)$ can be expressed as a finite sum \begin{equation}
\zexp(\Psi)=\sum_{j=0}^{\mu-1} r_{j+1}\pi_j,
\end{equation}
where $\mu=\deg(g_\zco(t))\kappa(g_\zco(\Psi))$, \begin{equation*}
\pi_j=\begin{cases}\mI &j=0\\
\prod_{k=1}^j (\Psi-\lambda_k\mI)&j=1, \ldots, \mu-1,
\end{cases}
\end{equation*}
and scalars $r_j=r_j(1)$ are given by solutions of the triangular system 
\begin{align*}
\dot{r}_1&=\lambda_1r_1 &\\
\dot{r}_j&=r_{j-1}+\lambda_j r_j &(j=2, \ldots, \mu)
\end{align*}
with initial values $r_1(0)=1$ and $r_j(0)=0$ for $j=2, \ldots, \mu$.
\end{theorem}

\begin{proof}
Allowing the order of the identity matrix $\mI$ to vary by context, Putzer's algorithm yields 
\begin{equation}
\exp(\varrho(\Psi))=\sum_{j=0}^{\mu-1}r_{j+1}P_j,
\end{equation}
where $P_0=\mI$ and $P_j$ is defined for $j=1, \ldots, \mu$ by \begin{align*}
P_j=\prod_{k=1}^j (\varrho(\Psi)-\lambda_k\mI)&=\prod_{k=1}^j \varrho(\Psi-\lambda_k\mI)\\
&=\varrho\left(\prod_{k=1}^j(\Psi-\lambda_k\mI)\right).
\end{align*}
Letting $\pi_j=\varrho^{-1}(P_j)$ for $j=1, \ldots, \mu$,  the result is obtained from the representation by $\zexp(\Psi)=\varrho^{-1}\left(\exp(\varrho(\Psi)\right)$.
\end{proof}

Theorem \ref{zeon Putzer} is illustrated by the following simple example. 

\begin{example} 
The zeon matrix \begin{equation*}
\Psi=\displaystyle\begin{pmatrix}
2 -2 \zeta _{\{1,2\}}-\zeta _{\{2\}} & +\zeta _{\{1\}}-2 \zeta _{\{2\}}+\zeta _{\{1,2\}} \\
-2 -2 \zeta _{\{1\}}-\zeta _{\{2\}} & 2+2 \zeta _{\{1\}}-\zeta _{\{2\}}-2 \zeta _{\{1,2\}} \\
\end{pmatrix}
\end{equation*}
has scalar projection $\zco\Psi=\begin{pmatrix}2&0\\-2&2\end{pmatrix}$ and
satisfies $\kappa(g_\zco(\zco\Psi))=3$.  Its scalar matrix representation \begin{equation*}
\varrho(\Psi)=\begin{pmatrix}
 2 & 0 & 0 & 0 & 0 & 0 & 0 & 0 \\
 0 & 2 & 0 & 0 & 1 & 0 & 0 & 0 \\
 -1 & 0 & 2 & 0 & -2 & 0 & 0 & 0 \\
 -2 & -1 & 0 & 2 & 1 & -2 & 1 & 0 \\
 -2 & 0 & 0 & 0 & 2 & 0 & 0 & 0 \\
 -2 & -2 & 0 & 0 & 2 & 2 & 0 & 0 \\
 -1 & 0 & -2 & 0 & -1 & 0 & 2 & 0 \\
 0 & -1 & -2 & -2 & -2 & -1 & 2 & 2 
\end{pmatrix}
\end{equation*}
has matrix annihilator polynomial $\Ann_\Psi=(t-2)^6$.  By Putzer's algorithm, \begin{equation*}
\exp(\varrho(A))=\sum_{j=0}^5 r_{j+1}P_{j},
\end{equation*}
where $P_0=\mI$ and $P_j=(\varrho(\Psi)-2\mI)^j$ for $j=1, \ldots, 5$.  
It follows that the zeon matrix exponential of $\Psi$ is given by \begin{equation*}
\zexp(\Psi)=\varrho^{-1}\left(\sum_{j=0}^5 r_{j+1}P_{j}\right)
=\sum_{j=0}^5 r_{j+1}(1)\varrho^{-1}(P_{j})
=\sum_{j=0}^5 r_{j+1}\pi_{j},
\end{equation*}
where $\{r_1, \ldots, r_6\}=\{e^2,e^2,\frac{e^2}{2},\frac{e^2}{6},\frac{e^2}{24},\frac{e^2}{120}\}$ and  
\begin{align*}
\pi_0 &= \begin{pmatrix}1&0\\0&1\end{pmatrix}\\
\pi_1&=\begin{pmatrix}
 -\zeta _{\{2\}}-2 \zeta _{\{1,2\}} & \zeta _{\{1\}}-2 \zeta _{\{2\}}+\zeta _{\{1,2\}} \\
-2-2 \zeta _{\{1\}}-\zeta _{\{2\}} & 2 \zeta _{\{1\}}-\zeta _{\{2\}}-2 \zeta _{\{1,2\}} \\
\end{pmatrix}\\
\pi_2&=\begin{pmatrix}
 -2 \zeta _{\{1\}}+4 \zeta _{\{2\}}+\zeta _{\{1,2\}} & -6 \zeta _{\{1,2\}} \\
 4-4 \zeta _{\{1\}} \zeta _{\{2\}}+10 \zeta _{\{1,2\}} & -2 \zeta _{\{1\}}+4 \zeta _{\{2\}} -3 \zeta _{\{1,2\}}\\
\end{pmatrix}\\
\pi_3&=\begin{pmatrix}
 14 \zeta _{\{1,2\}} & 8 \zeta _{\{1,2\}} \\
 4 \zeta _{\{1\}}-8 \zeta _{\{2\}} +4 \zeta _{\{1,2\}}& 22 \zeta _{\{1,2\}} \\
\end{pmatrix}\\
\pi_4&=\begin{pmatrix}
 -16 \zeta _{\{1,2\}} & 0 \\
 -48 \zeta _{\{1,2\}} & -16 \zeta _{\{1,2\}} \\
\end{pmatrix}\\
\pi_5&=\begin{pmatrix}
 0 & 0 \\
 32 \zeta _{\{1,2\}} & 0 \\
\end{pmatrix}.
\end{align*}
Hence, 
\begin{equation*}
\zexp(\Psi)=e^2\begin{pmatrix}
 1-\zeta _{\{1\}}+ \zeta _{\{2\}}+\frac{1}{6}  \zeta _{\{1,2\}} &\zeta _{\{1\}}-2  \zeta _{\{2\}} -\frac{2}{3}\zeta _{\{1,2\}} \\
 -2-\frac{10}{3}  \zeta _{\{1\}}-\frac{1}{3} \zeta _{\{2\}}+\frac{59}{15} \zeta _{\{1,2\}} & 1+ \zeta _{\{1\}}+ \zeta _{\{2\}}-\frac{1}{2} \zeta _{\{1,2\}}\\
\end{pmatrix}.
\end{equation*}
\end{example}

\subsection{Elementary Zeon Matrix Functions}\label{elementary functions}

Using Putzer's algorithm, the following zeon elementary matrix functions can be computed as finite sums: \begin{align*}
\zcos(X)=\frac{1}{2}(\zexp(\I X)+\zexp(-\I X)),&\hskip20pt\zsin(X)=\frac{1}{2}(\zexp(\I X)-\zexp(-\I X)),\\
\zcosh(X)=\frac{1}{2}(\zexp(X)+\zexp(-X)),&\hskip20pt\zsinh(X)=\frac{1}{2}(\zexp(X)-\zexp(-X)).
\end{align*}

\begin{remark}
As seen in the work of Adkins, the coefficients appearing in Putzer's algorithm can also be computed with the inverse Laplace transform~\cite{Adkins}.  This can be much quicker than computing solutions of the triangular system of differential equations appearing in Putzer's original algorithm.
\end{remark}

\section{The Zeon Matrix Logarithm}\label{logarithm section}

It is known (see \cite{higham}) that a complex matrix has a logarithm if and only if it is invertible. The logarithm is not unique; however, when a matrix has no negative real eigenvalues, there is a unique logarithm having eigenvalues all lying in the strip  $\{z\in \mathbb{C}: -\pi<\Im z<\pi\}$.  This logarithm is referred to as the {\em principal logarithm}.   

Logarithms of zeon matrices are computed using matrix representations.  

\begin{proposition}
Let $\Psi\in\M_m(\CZ_n)$.  If $\zco\Psi$ is nonsingular, then a logarithm of $\Psi$ is given by $\zlog\Psi=\varrho^{-1}(\Log(\varrho(\Psi)))$.  Moreover, if the eigenvalues of $\zco\Psi$ lie in the strip $\{z\in \mathbb{C}: -\pi<\Im z<\pi\}$, then this logarithm is unique.
\end{proposition}

Explicit formulas for the matrix logarithm and principal matrix logarithm can be found in several works, including Cardoso~\cite{Cardoso}, Mou\c{c}ouf and Zriaa~\cite{Moucouf}, and Abderr\'{a}man Marrero, Ben Taher, and Rachidi~\cite{Abderraman}.

The following result of Cardoso provides a nice analog of Putzer's algorithm for the matrix logarithm that will guide our discussion of the zeon matrix logarithm~\cite{Cardoso}. 

\subsection*{Cardoso's Result}

Given invertible $A\in\M_m(\mathbb{C})$, let $p(\lambda)=\lambda^k+c_1\lambda^{k-1}+\cdots+c_{k-1}\lambda+c_k$ be a polynomial with complex coefficients such that $p(A)=\zm$ and let \begin{equation*}
C=\begin{pmatrix}
0&\cdots&0&-c_{k}\\
&&&-c_{k-1}\\
&\mI_{k-1}&&\vdots\\
&&&-c_2\\
&&&-c_1
\end{pmatrix}.
\end{equation*}
Let $D=\{t\in\mathbb{R}: \sigma(\mI-At)\cap \mathbb{R}^-=\varnothing\}$, where $\sigma(\mI-At)$ denotes the spectrum of $\mI-At$ and $\mathbb{R}^-$ denotes the  negative real axis.  Suppose the vector function $[f_1(t), \ldots, f_\kappa(t)]^\intercal$ is the solution in $D$ of the initial value problem $(\mI-Ct)\dot{x}(t)=-e_2,\,\,x(0)=0$,
where $e_2=[0\,1\,0\,\ldots\,0]^\intercal$.  Then,
\begin{equation*}
\Log(\mI-At)=f_1(t)\mI+f_2(t)(\mI-A)+\cdots f_k(t)(\mI-A)^{k-1}\hskip20pt(\forall t\in D).
\end{equation*}
In particular, \begin{equation}\label{matrix log eqn}
\Log{A}=\sum_{j=1}^k f_j(1)(\mI-A)^j.
\end{equation}

Using the zeon matrix principal annihilator polynomial, Cardoso's approach is now extended to the zeon matrix logarithm.

\begin{theorem}[The Zeon Matrix Principal Logarithm]\label{zeonCardoso}
Let $\Psi\in\M_m(\CZ_n)$ be an invertible zeon matrix such that $\zco\Psi$ has no eigenvalues on the negative real axis.  Let $g_\zco(t)$ denote the minimal polynomial of $\zco \Psi$, let $d=\deg(g_\zco(t))$, and let $\kappa=\kappa(g_\zco(\Psi))$.  Let the principal annihilator polynomial of $\Psi$ be expressed in the form \begin{equation*}
\Ann_\Psi(t)=(g_\zco(t))^{\kappa}=t^{d\kappa}+c_1t^{d\kappa-1}+\cdots+c_{d\kappa-1}t+c_{d\kappa},
\end{equation*}
 and define the $d\kappa\times d\kappa$ matrix $C$ by \begin{equation*}
C=\begin{pmatrix}
0&\cdots&0&-c_{d\kappa}\\
&&&-c_{d\kappa-1}\\
&\mI_{d\kappa-1}&&\vdots\\
&&&-c_2\\
&&&-c_1
\end{pmatrix}.
\end{equation*}
Suppose the vector function $[f_1(t), \ldots, f_{d \kappa}(t)]^\intercal$ is the solution in $D$ of the initial value problem \begin{equation*}
(\mI-Ct)\dot{x}(t)=-e_2,\,\,x(0)=0
\end{equation*}
where $e_2=[0\,1\,0\,\ldots\,0]^\intercal$.  Then,\begin{equation}\label{zeon matrix log eqn}
\zlog{\Psi}=\sum_{j=1}^{d \kappa} f_j(1)(\mI-\Psi)^{j-1}.
\end{equation}
\end{theorem}

\begin{proof}
The result is an immediate corollary of Cardoso's result via the representation $\varrho(\Psi)$. In particular, \begin{align*}
\Log(\varrho(\Psi))&=\sum_{j=1}^{d \kappa} f_j(1)(\mI-\varrho(\Psi))^j\\
&=\varrho\left(\sum_{j=1}^{d \kappa} f_j(1)(\mI-\Psi)^j\right).
\end{align*}
The result then follows from  $\zlog(\Psi)=\varrho^{-1}\left(\Log(\varrho(\Psi)\right)$.
\end{proof}

The matrices can be notationally cumbersome, but a very simple example is presented here.

\begin{example}
Consider the matrix $\Psi\in\M_2(\CZ_2)$ given by \begin{equation*}
\Psi=\begin{pmatrix}
 7 & -3-\zeta _{\{1\}} \\
 -4+5 \zeta _{\{1\}} & 3+6 \zeta _{\{1\}}\end{pmatrix}.
\end{equation*}
The scalar matrix $\zco\Psi=\begin{pmatrix}7&-3\\-4&3\end{pmatrix}$ has eigenvalues 1 and 9, so the principal matrix logarithm exists.  The principal annihilator polynomial of $\mI-\varrho(\Psi)$ is  $\Ann_\Psi(t)=\left(t^2+8t\right)^2=t^4+16 t^3+64 t^2$.  Applying Theorem \ref{zeonCardoso}, we find \begin{equation*}
\{f_j(1):j=1, \ldots, 4\}=
\left\{0,-1,\frac{3 \ln 3}{32}-\frac{19}{72},\frac{\ln 3}{128}-\frac{5}{288}\right\},
\end{equation*} and hence 
\begin{align*}
\zlog(\Psi)&=-(\mI-\Psi)+\left(\frac{3\ln 3}{32}-\frac{19}{72}\right)(\mI-\Psi)^2+\left(\frac{\ln 3}{128}-\frac{5}{288}\right)(\mI-\Psi)^3\\
&=\begin{pmatrix}
 \frac{3 \ln 3}{2}+\left(\frac{71}{48}-\frac{25 \ln 3}{64}\right) \zeta _{\{1\}} & -\frac{3 \ln 3}{4}+\left(\frac{211}{96}-\frac{101 \ln 3}{128}\right) \zeta _{\{1\}} \\
-\ln 3+ \left(\frac{211}{72}+\frac{17 \ln 3}{32}\right) \zeta _{\{1\}} & +\frac{\ln 3}{2}+\left(\frac{635}{144}+\frac{25 \ln 3}{64}\right) \zeta _{\{1\}} \end{pmatrix}.
\end{align*}
\end{example}

\subsection*{Zeon Matrix Inverse Functions}

Analogous to expressing elementary zeon matrix functions in terms of the zeon matrix exponential in Section \ref{elementary functions}, we now wish to express the inverse zeon matrix functions  $\zacos$, $\zacosh$, $\zasin$, and $\zasinh$ in terms of zeon matrix logarithms.  First, a discussion of zeon matrix square roots is necessary.  

If $A\in\M_m(\mathbb{C})$ has no eigenvalues on the closed negative real line then there is a unique principal square root $A^{1/2}$ whose eigenvalues all lie in the open right half-plane.  If $A$ is real, then so is $A^{1/2}$ \cite{higham}.  It follows that a zeon matrix $\Psi\in\M_m(\CZ)$ has a square root if and only if its representation $A=\varrho(\Psi)$ has a square root.  In this case, letting $\Psi^{1/2}=\varrho^{-1}(A^{1/2})$ we immediately see that \begin{align*}
(\Psi^{1/2})^2&=\varrho^{-1}(A^{1/2})\varrho^{-1}(A^{1/2})\\
&=\varrho^{-1}(A^{1/2}A^{1/2})\\
&=\varrho^{-1}(A)=\Psi.
\end{align*}
We thereby obtain the following proposition.

\begin{proposition}\label{unique principal square root}
Let $\Psi\in\M_m(\CZ_n)$ be a zeon matrix whose minimal polynomial has no zeros on the closed negative real line.  Then $\Psi$ has a unique principal square root given by $\Psi^{1/2}=\varrho^{-1}(A^{1/2})$, where $A=\varrho(\Psi)\in\M_{m2^n}(\mathbb{C})$ is the matrix representation of $\Psi$. 
\end{proposition}

More generally, the existence of square roots is guaranteed for any matrix having no more than one zero eigenvalue by considering the Schur decomposition.  Every complex-valued square matrix $A$ has a Schur decomposition given by $A=QUQ^\dagger$, where $Q$ is unitary and $U$ is upper triangular.  If at most one of the eigenvalues of $A$ is zero, then a square root of $A$ is given by $A^{1/2}=QU^{1/2}Q^\dagger$.    

It is worth noting that if $\zco\Psi$ has a simple eigenvalue 0 and $\zdu\Psi$ is nonzero, then the multiplicity of 0  as an eigenvalue of $\varrho(\Psi)$ is clearly greater than 1.  We thus arrive at the following theorem.

\begin{theorem}\label{existence of square root}
Let $\Psi\in\M_m(\CZ_n)$ be a zeon matrix having nonzero dual part $\zdu\Psi=\Psi-\zco\Psi$. If $\Psi$ is invertible, then $\Psi$ has a square root given by $\Psi^{1/2}=\varrho^{-1}(A^{1/2})$, where $A^{1/2}$ is a square root of the matrix representation $A=\varrho(\Psi)\in\M_{m2^n}(\mathbb{C})$. 
\end{theorem}

\begin{proof}
If $\Psi$ is invertible, then all eigenvalues of $\varrho(\Psi)$ are nonzero.  Considering the Schur decomposition $\varrho(\Psi)=QUQ^\dagger$ where $Q\in\M_{m2^n}$ is unitary and $U$ is upper triangular, a square root of $\Psi$ is given by \begin{equation*}
\Psi^{1/2}=\varrho^{-1}(QU^{1/2}Q^\dagger).
\end{equation*} 
\end{proof}

Following the work by Aprahamian and Higham on complex matrix inverse functions \cite{Aprahamian}, formulations of zeon matrix inverse trigonometric and inverse hyperbolic functions can now be expressed as finite sums.

\begin{theorem}
Let $\Upsilon\in\M_m(\CZ_n)$. If $(\zco \Upsilon)^2-\mI$ and $\Upsilon+\sqrt{\Upsilon^2-\mI}$ are invertible, then  
\begin{align*}
\zacos(\Upsilon)=-\I\zlog(\Upsilon+\sqrt{\Upsilon^2-\mI}),&\hskip20pt\zacosh(\Upsilon)=\zlog(\Upsilon+\sqrt{\Upsilon^2-\mI}).
\end{align*}
If $\mI-(\zco \Upsilon)^2$ and $\I \Upsilon+\sqrt{\mI-\Upsilon^2}$ are invertible, then 
\begin{equation*}
\zasin(\Upsilon)=-\I\zlog(\I \Upsilon+\sqrt{\mI-\Upsilon^2}).
\end{equation*}
If $(\zco \Upsilon)^2+\mI$ and $\Upsilon+\sqrt{\Upsilon^2+\mI}$ are invertible, then 
\begin{equation*} 
\zasinh(\Upsilon)=\zlog(\Upsilon+\sqrt{\Upsilon^2+\mI}).
\end{equation*}
\end{theorem}

\begin{proof}
If $(\zco \Upsilon)^2-\mI$ is invertible, then $\Upsilon^2-\mI$ has a square root by Theorem \ref{existence of square root}.  Further, if  $\Upsilon+\sqrt{\Upsilon^2-\mI}$ is invertible, then a logarithm $\zlog(\Upsilon+\sqrt{\Upsilon^2-\mI})$ exists.
Let $\Theta=\zlog(\Upsilon+\sqrt{\Upsilon^2-\mI})\in\M_m(\CZ_n)$.  Observing that $(\I \Upsilon+\sqrt{\Upsilon^2-\mI})^{-1}=\Upsilon-\sqrt{\Upsilon^2-\mI}$, we have
\begin{align*}
\zcosh \Theta&=(\zexp(\Theta)+\zexp(-\Theta))/2\\
&=(\Upsilon+\sqrt{\Upsilon^2-\mI}+(\Upsilon+\sqrt{\Upsilon^2-\mI})^{-1})/2\\
&=(\Upsilon+\sqrt{\Upsilon^2-\mI}+\Upsilon-\sqrt{\Upsilon^2-\mI})/2\\
&=\Upsilon.
\end{align*}
Similarly, letting $\Theta=-\I\zlog(\Upsilon+\sqrt{\Upsilon^2-\mI})$, we have  
\begin{align*}
\zcos \Theta&=(\zexp(\I \Theta)+\zexp(-\I \Theta))/2\\
&=(\Upsilon+\sqrt{\Upsilon^2-\mI}+(\Upsilon+\sqrt{\Upsilon^2-\mI})^{-1})/2\\
&=(\Upsilon+\sqrt{\Upsilon^2-\mI}+\Upsilon-\sqrt{\Upsilon^2-\mI})/2\\
&=\Upsilon.
\end{align*}
The formulas for $\zasin$ and $\zasinh$ are verified in similar fashion.  When $\mI-(\zco \Upsilon)^2$ is invertible, $\sqrt{\mI-\Upsilon^2}$ exists, and invertibility of $\I \Upsilon+\sqrt{\mI-\Upsilon^2}$ guarantees the existence of a logarithm $\zlog(\I \Upsilon+\sqrt{\mI-\Upsilon^2})$.  Observing that $(\I \Upsilon+\sqrt{\mI-\Upsilon^2})^{-1}=-\I \Upsilon+\sqrt{\mI-\Upsilon^2}$ and letting $\Theta=-\I\zlog(\I \Upsilon+\sqrt{\mI-\Upsilon^2})$ then gives
\begin{align*}
\zsin \Theta&=(\zexp(\I \Theta)-\zexp(-\I \Theta))/(2\I)\\
&=(\I \Upsilon+\sqrt{\mI-\Upsilon^2}-(\I \Upsilon+\sqrt{\mI-\Upsilon^2})^{-1})/(2\I)\\
&=(\I \Upsilon+\sqrt{\mI-\Upsilon^2}+\I \Upsilon-\sqrt{\mI-\Upsilon^2})/(2\I)\\
&=\Upsilon.
\end{align*}
Finally, when $(\zco \Upsilon)^2+\mI$ is invertible, $\sqrt{\Upsilon^2+\mI}$ exists, and invertibility of $\I \Upsilon+\sqrt{\Upsilon^2+\mI}$ guarantees the existence of a logarithm $\zlog(\sqrt{\mI-\Upsilon^2}+\Upsilon)$.  Observing that $(\Upsilon+\sqrt{\mI-\Upsilon^2})^{-1}=- \Upsilon+\sqrt{\mI-\Upsilon^2}$ and letting $\Theta=-\I\zlog(\Upsilon+\sqrt{\Upsilon^2+\mI})$ then gives
\begin{align*}
\zsinh \Theta&=(\zexp(\I \Theta)-\zexp(-\Theta))/2\\
&=(\Upsilon+\sqrt{\Upsilon^2+\mI}-(\Upsilon+\sqrt{\Upsilon^2+\mI})^{-1})/2\\
&=(\Upsilon+\sqrt{\mI-\Upsilon^2}+\Upsilon-\sqrt{\mI-\Upsilon^2})/2\\
&=\Upsilon.
\end{align*}
\end{proof}

Finally, we return to the promised discussion of graph-theoretic interpretations and applications of zeon matrix functions.

\section{Graph-Theoretic Interpretations}\label{graph-theoretic}

Let $G=(V,E)$ be a simple graph on $n$ labeled vertices $V=\{v_1, \ldots, v_n\}$ and edges $E$ consisting of unordered pairs of vertices.  The {\em nilpotent adjacency matrix of $G$} is defined as the $n\times n$ matrix $\Phi=(\varphi_{ij})$ having entries in ${\CZ_n}$ determined as follows:
\begin{equation*}
\varphi_{ij}=\begin{cases}
0&\{v_i, v_j\}\notin E,\\
\zeta_{\{j\}}& \{v_i, v_j\}\in E.
\end{cases}
\end{equation*}
Equivalently, $\Phi=A\mathcal{Z}_n$, where $A$ is the graph's adjacency matrix and $\mathcal{Z}_n={\rm diag}(\zeta_{\{1\}}, \ldots, \zeta_{\{n\}})$ is the diagonal matrix of zeon generators.

Modifying Dirac notation, let us define $\langle \zeta_{\{i\}} \vert$ to denote the row vector whose entries are all zero, except the $i$th column, which is $\zeta_{\{i\}}$.  Similarly, $\vert j\rangle$ will denote the column vector with $1$ in the $j$th row and zeros elsewhere.  

Because the generators of $\CZ_n$ square to zero, a straightforward inductive argument shows that the nonzero terms of $\left<v_i\vert\Phi^k\vert v_j\right>$ are multivectors corresponding to two types of $k$-walks from $v_i$ to $v_j$:
self-avoiding walks (i.e., walks with no repeated vertices), and walks in which $v_i$ is repeated exactly once at some step but are otherwise self-avoiding.   For $i\ne j$, multiplication by $\zeta_{\{i\}}$ cancels walks of the second type so that nonzero terms represent paths from $v_i$ to $v_j$.   

When $i=j$, walks of the second type are zeroed in the $k^{\rm th}$ step when the walk is closed. Hence, terms of $\left<v_i\vert \Phi^k\vert v_i\right>$ represent the collection of $k$-cycles based at $v_i$.  We thereby arrive at the following result as formulated in \cite{zeon laplacian}.

\begin{description}
\item [Nil-Structure Theorem.]
Let $\Phi$ be the nilpotent adjacency matrix of an
$n$-vertex graph $G$, and let $k\in\mathbb{N}$.  For $1\le i\ne j \le n$, 
\begin{equation*}
\left<\zeta_{\{i\}}\vert\Phi^k\vert v_j\right>=\sum_{\genfrac{}{}{0pt}{}{(w_1,\ldots, w_k)\in V^k}{(w_k=v_j)\wedge(m\ne \ell\Rightarrow w_m\ne w_\ell)}}\zeta_{(w_1,\ldots, w_k)}=
\sum_{\genfrac{}{}{0pt}{}{I\subseteq V}{|I|=k+1}}\omega_I \zeta_{I},\end{equation*}
where $\omega_I$ denotes the number of $k$-paths from $v_i$ to $v_j$.  Further,  when $1\le i \le n$,
\begin{equation*}
\left<v_i\vert\Phi^k\vert v_i\right>=\sum_{\genfrac{}{}{0pt}{}{I\subseteq V}{|I|=k}}\omega_I \zeta_{I},\end{equation*}
where $\omega_I$ denotes the number of $k$-cycles on vertex set $I$ based at $v_i\in I$.  
\end{description}

A natural extension of the nilpotent adjacency matrix is the zeon combinatorial Laplacian.  Where the ordinary combinatorial Laplacian of a graph reveals information about the graph's spanning trees, the zeon combinatorial Laplacian also reveals information about the graph's cycles and paths.

Given the nilpotent adjacency matrix $\Phi$ of a graph $G$, the {\em zeon combinatorial Laplacian of $G$} is defined by $\Lambda=\Delta-\Phi$, where $\Delta$ is the diagonal matrix of vertex degrees in $G$.  Since $\zco(\Lambda)=\Delta$ is invertible if and only if all of its diagonal entries are nonzero, the zeon Laplacian of a simple graph $G$ is invertible if and only if $G$ has no isolated vertices.  

Letting $\Lambda$ denote the zeon combinatorial Laplacian of a simple graph $G$ on $n$ non-isolated vertices, the following holds for $1\le i\ne j\le n$:
\begin{eqnarray*}
\langle \zeta_{\{i\}}\vert \Lambda^{-1}\vert v_j\rangle&=&\sum_{k=1}^n  \sum_{\{I: |I|=k+1\}}\frac{1}{\deg(v_I)}\omega_I\zeta_I,
\end{eqnarray*}
where $\omega_I$ denotes the number of paths of length $k$ from vertex $v_i$ to vertex $v_j$ on vertices indexed by $I$ and $\deg(v_I)=\prod_{j\in I}\deg(v_j)$ \cite{zeon laplacian}.

As a corollary, entries along the main diagonal of $\Lambda^{-1}$ enumerate the graph's cycles.  

\begin{proposition}
Let $\Lambda$ denote the zeon Laplacian of a simple graph $G$ on $n$ non-isolated vertices.  For $1\le  j\le n$, the following holds:
\begin{eqnarray*}
\langle v_j\vert \Lambda^{-1}\vert v_j\rangle&=&\deg(v_j)^{-1}\left(1+\sum_{I\subseteq[n]}\frac{1}{\deg(v_I)}\omega_I\zeta_I\right),
\end{eqnarray*}
where $\omega_I$ denotes the number of cycles  based at vertex $v_j$ on vertices indexed by $I$.  
\end{proposition}

\begin{proof}
We begin by observing that for any $j=1, \ldots, n$, \begin{align*}
1=\langle j\vert \Lambda^{-1}\Lambda\vert v\rangle&=
\sum_{\ell=1}^n\langle j\vert \Lambda^{-1}\vert\ell\rangle\langle \ell\vert\Lambda\vert j\rangle\\
&=\deg(v_j)\langle j\vert\Lambda^{-1}\vert j\rangle-\sum_{v_\ell\in\mathcal{N}(v_j)}\zeta_{\{\ell\}}\langle j\vert\Lambda^{-1}\vert \ell\rangle,
\end{align*} 
so that 
\begin{align*}
\langle j\vert\Lambda^{-1}\vert j\rangle&=\deg(v_j)^{-1}\left(1+\sum_{v_\ell\in\mathcal{N}(v_j)}\langle j\vert\Lambda^{-1}\vert \zeta_{\{\ell\}}\rangle\right).
\end{align*}
The result now follows  by interpreting the sum as a sum over paths from $v_j$ to $v_\ell$ for each neighbor $v_\ell$ of $v_j$.
\end{proof}

Let $\langle\CZ_n\rangle_{2\mathbb{Z}}$ denote the {\em even subalgebra} of $\CZ_n$.  In particular, this is the subalgebra of $\CZ_n$ spanned by basis blades of even degree.   A well-known result of graph theory is that $G$ is bipartite if and only if all cycles are of even length.  Putting things together, we arrive at our final result.

\begin{theorem}
Let $\Phi$ be the nilpotent adjacency matrix of a graph $G=(V,E)$ on $n$ non-isolated vertices.  Let $g_\Phi(t)$ be the matrix minimal polynomial of $\Phi$,  let  $\Lambda=\Delta-\Phi$ denote the zeon combinatorial Laplacian of $G$, and let $\Ann_\Lambda(t)$ denote the principal annihilator polynomial of $\Lambda$.  \begin{enumerate}
\item The following are equivalent:
\begin{enumerate}[i.]
\item $G$ is bipartite;
\item  $\tr \Lambda^{-1}\in \langle\CZ_n\rangle_{2\mathbb{Z}}$;
\item  $\tr\zexp(\Phi)\in \langle\CZ_n\rangle_{2\mathbb{Z}}$;
\item  $\tr\zexp(\Phi)=\tr\zcosh(\Phi)$.
\end{enumerate}
\item Further, the following are equivalent:
\begin{enumerate}[a.]
\item $G$ is Hamiltonian;
\item $\tr\Phi^n\ne 0$;
\item  $\langle\tr \Lambda^{-1}\rangle_n\ne 0$;
\item  $\langle\tr\zexp(\Phi)\rangle_n\ne 0$.
\end{enumerate}
\item Moreover, $G$ contains a {\em Hamiltonian path} if and only if $\deg(g_\Phi(t))=n+1$ or, equivalently, $\deg(\Ann_\Lambda(t))=(n+1)\nu$, where $\nu$ is the number of distinct vertex degrees occurring in $G$..
\end{enumerate}
\end{theorem}

\begin{figure}[h]
$$\fbox{\includegraphics[width=200pt]{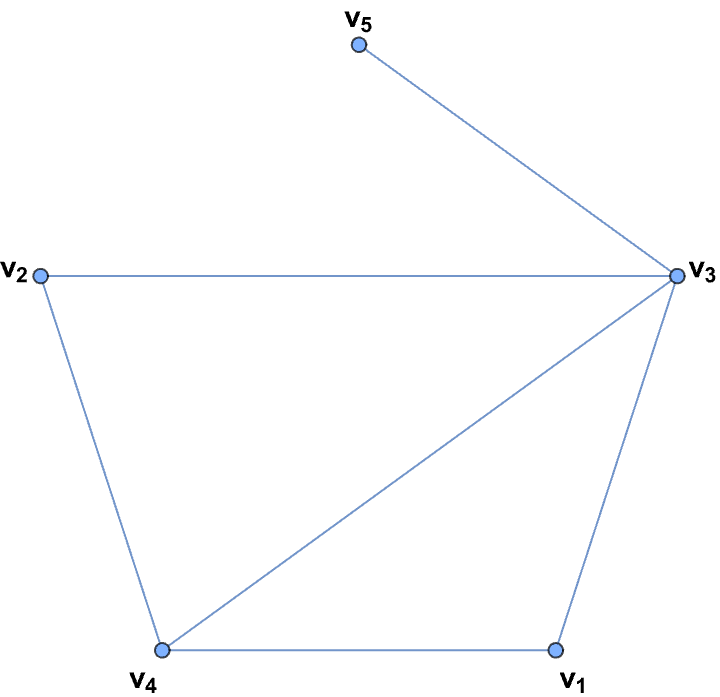}}$$
\caption{A five-vertex graph.\label{5v example}}
\end{figure}

\begin{example}
The zeon combinatorial Laplacian of the graph seen in Figure \ref{5v example} is 
\begin{equation*}
\Lambda = \begin{pmatrix}
 2 & 0 & -\zeta _{\{3\}} & -\zeta _{\{4\}} & 0 \\
 0 & 2 & -\zeta _{\{3\}} & -\zeta _{\{4\}} & 0 \\
 -\zeta _{\{1\}} & -\zeta _{\{2\}} & 4 & -\zeta _{\{4\}} & -\zeta _{\{5\}} \\
 -\zeta _{\{1\}} & -\zeta _{\{2\}} & -\zeta _{\{3\}} & 3 & 0 \\
 0 & 0 & -\zeta _{\{3\}} & 0 & 1 \\
\end{pmatrix},
\end{equation*}
and the diagonal elements of $\Lambda^{-1}$ are as follows:
\begin{align*}
\langle1\vert\Lambda ^{-1}\vert 1\rangle &= \frac{1}{2}+\frac{1}{16} \zeta _{\{1,3\}}+\frac{1}{12} \zeta _{\{1,4\}}+\frac{1}{24} \zeta _{\{1,3,4\}}+\frac{1}{48} \zeta _{\{1,2,3,4\}}\\
\langle2|\Lambda ^{-1}|2\rangle  &=\frac{1}{2}+\frac{1}{16} \zeta _{\{2,3\}}+\frac{1}{12} \zeta _{\{2,4\}}+\frac{1}{24} \zeta _{\{2,3,4\}}+\frac{1}{48} \zeta _{\{1,2,3,4\}}\\
\langle3|\Lambda ^{-1}|3\rangle&=\frac{1}{4}+\frac{1}{32} \zeta _{\{1,3\}}+\frac{1}{32} \zeta _{\{2,3\}}+\frac{1}{48} \zeta _{\{3,4\}}+\frac{1}{16} \zeta _{\{3,5\}}+\frac{1}{48} \zeta _{\{1,3,4\}}\\
&+\frac{1}{48} \zeta _{\{2,3,4\}}+\frac{1}{96} \zeta _{\{1,2,3,4\}}\\
\langle4|\Lambda ^{-1}|4\rangle&= \frac{1}{3}+\frac{1}{18} \zeta _{\{1,4\}}+\frac{1}{18} \zeta _{\{2,4\}}+\frac{1}{36} \zeta _{\{3,4\}}+\frac{1}{36} \zeta _{\{1,3,4\}}+\frac{1}{36} \zeta _{\{2,3,4\}}\\
&+\frac{1}{72} \zeta _{\{1,2,3,4\}}\\
\langle5|\Lambda ^{-1}|5\rangle&= 1+\frac{1}{4} \zeta _{\{3,5\}}.
\end{align*}

Further, we compute  \begin{align*}
\tr\zexp(\Phi)&=5+\zeta _{\{1,3\}}+\zeta _{\{1,4\}}+\zeta _{\{2,3\}}+\zeta _{\{2,4\}}+\zeta _{\{3,5\}}\\
&\,\,+\frac{1}{2} \zeta _{\{1,3,4\}}+\frac{1}{2} \zeta _{\{2,3,4\}}+\frac{1}{3} \zeta _{\{1,2,3,4\}}.
\end{align*}

By inspection, $G$ is clearly not Hamiltonian.  Indeed, $\langle\tr\zexp(\Phi)\rangle_5=0$ and $\langle\tr\Lambda^{-1}\rangle_5=0$.  Moreover, $G$ is not bipartite; 
$\tr\Lambda^{-1}\notin\langle\CZ_5\rangle_{2\mathbb{Z}}$ and 
 $\tr\zexp(\Phi)\notin\langle\CZ_5\rangle_{2\mathbb{Z}}$.
\end{example}

\section{Concluding Remarks}\label{conclusion}

The minimal polynomial of $\Psi\in\M_m(\CZ_n)$ is the minimal polynomial of the representation $\varrho(\Psi)$, a matrix of order $m2^n$.  The principal annihilator polynomial is defined using the order-$m$ scalar projection $\zco\Psi$.  Zeros of these annihilator polynomials depend only on the scalar matrix $\zco\Psi$, and the polynomials' degrees (each bounded above by $m(n+1)$) govern the number of terms required to express a zeon matrix function as a finite sum rather than an infinite power series.  From a theoretical standpoint, this eliminates concerns about convergence, and often it results in simpler computations.  

On the other hand, computations can still be quite difficult, especially in higher-dimensional zeon algebras.  Approximating zeon matrix functions as partial sums of power series within prescribed error bounds can be quicker in many cases.  A proper study of this requires a discussion of zeon matrix norms, which have been recently explored in Barnes' master's thesis \cite{Barnes}.  

As a topic of study, zeon matrices offer many avenues for investigation.  A spectral theorem has been developed \cite{zeon spectral theorem} and ``weakly unitary'' zeon matrices associated with graphs have been shown to enumerate vertex sets and count the paths and cycles they contain~\cite{weakly unitary zeon matrices}.  The broader theory of zeon matrix groups, their interrelationships, and their applications remains unexplored. 

\subsubsection*{Acknowledgments}

The author thanks Julien Menet for helpful comments on an earlier version of this manuscript.

\end{document}